\documentclass[12pt]{amsart}
\usepackage{amsfonts}
\usepackage{amsfonts,latexsym,rawfonts,amsmath,amssymb,amsthm}
\usepackage[plainpages=false]{hyperref}
\usepackage{graphicx}

\numberwithin{equation}{section}

\RequirePackage{color}
\theoremstyle{plain}

\newtheorem{theorem}{Theorem}[section]

\newtheorem{corollary}{Corollary}[section]
\newtheorem{definition}{Definition}[section]

\newtheorem{lemma}[theorem]{Lemma}

\newtheorem{remark}[theorem]{Remark}
\newtheorem{pro}[theorem]{Problem}

\newcommand{\beq}{\begin{equation}}
\newcommand{\eeq}{\end{equation}}
\newcommand{\beqs}{\begin{eqnarray*}}
\newcommand{\eeqs}{\end{eqnarray*}}
\newcommand{\beqn}{\begin{eqnarray}}
\newcommand{\eeqn}{\end{eqnarray}}
\newcommand{\beqa}{\begin{array}}
\newcommand{\eeqa}{\end{array}}

\def\phi{\varphi}

\numberwithin{equation}{section}

\begin{document}
\setlength{\baselineskip}{1.2\baselineskip}
\title[Fuchsian convex bodies]
{$L_p$ Brunn-Minkowski theory for Fuchsian convex bodies}

\author{Li Chen}
\address{Faculty of Mathematics and Statistics, Hubei Key Laboratory of Applied Mathematics, Hubei University,  Wuhan 430062, P.R. China}
\email{chernli@163.com}

\author{Qiang Tu$^{\ast}$}
\address{Faculty of Mathematics and Statistics, Hubei Key Laboratory of Applied Mathematics, Hubei University,  Wuhan 430062, P.R. China}
\email{qiangtu@hubu.edu.cn}

%\thanks{This research was supported by the National Natural Science Foundation of China No. 12101206; the Natural Science Foundation of Hubei Province, China, No. 2023AFB730}

\thanks{$\ast$ Corresponding author}

\date{}
%\maketitle
\begin{abstract}
In this paper, we introduced Firey $p$-sums of Fuchsian convex bodies for $0<p<1$ in Minkowski space
and established a Brunn-Minkowski theory for each $0<p<1$ including
$L_p$ reversed Brunn-Minkowski inequality and $L_p$ Minkowski problem.
Moreover, we will solve the smooth $L_p$ Minkowski problem in Minkowski space for $p\in \mathbb{R}$.
\end{abstract}

\maketitle {\it \small{{\bf Keywords}: Fuchsian convex bodies, Minkowski space, Brunn-Minkowski theory,
Monge-Amp\`ere type equations.}

 }

%%%%%%%%%%%%%%%%%%%%%%%%%%%%%%%%%%%%%%%%%%%%%%%%%%%%%%%%%%%%%%%%%%%%%%%%%%%%%%%%%
%%%%%%%%%%%%%%%%%%%%%%%%%%%%%%%%%%%%%%%%%%%%%%%%%%%%%%%%%%%%%%%%%%%%%%%%%%%%%%%%%
\section{Introduction}
%%%%%%%%%%%%%%%%%%%%%%%%%%%%%%%%%%%%%%%%%%%%%%%%%%%%%%%%%%%%%%%%%%%%%%%%%%%%%%%%%
%%%%%%%%%%%%%%%%%%%%%%%%%%%%%%%%%%%%%%%%%%%%%%%%%%%%%%%%%%%%%%%%%%%%%%%%%%%%%%%%%

The Brunn-Minkowski theory is the heart of the classical convex geometry.
This theory could be developed from a few
basic concepts of convex bodies: support functions, Minkowski combinations, and mixed
volumes. Its basic results including the Brunn-Minkowski inequality and
Minkowski problem \cite{Sch14, Min1, Min2, Al1, Al2, Al3, Le38,
Ni53, Po52, CY76}. Later, Firey \cite{Fir62}
extended the notion of a Minkowski combination and introduced
what he called $p$-sums for each real $p>1$.
Then, Lutwak \cite{Lu1,Lu2} showed that these Firey
combinations lead to a Brunn-Minkowski theory for each $p>1$. In details,
He established the $L_p$ Brunn-Minkowski inequality and proposed $L_p$
Minkowski problem. We
refer the reader to \cite{CW06, BLYZ13, CLZ19, HLYZ05, Zh14, JLW18, JLZ16, Lu-1,Lu-2,Lu-3,Zh15}
for various aspects of the
$L_p$ Minkowski problem.

Ten years ago, Fillastre \cite{FF13} developed the Brunn-Minkowski theory
for Fuchsian convex bodies in Minkowski space.
He showed the geometry of Fuchsian convex bodies
in the Minkowski space is the right analogue of the classical geometry of convex
bodies in the Euclidean space. In this paper,
we introduce Firey $p$-sums of Fuchsian convex bodies in Minkowski space for $0<p<1$
and established a Brunn-Minkowski theory of Fuchsian convex bodies for each $0<p<1$.

We first established $L_p$ reversed Brunn-Minkowski inequality for $0<p<1$ (See Theorem \ref{pRIMI} in Section 3).

\begin{theorem}
For any $K, L \in \mathcal{K}_{G}$ and $0<p<1$, we have
\begin{equation*}
\mathrm{covol}(K+_{p}L)^{\frac{p}{n+1}}\leq \mathrm{covol}(K)^{\frac{p}{n+1}}+\mathrm{covol}(L)^{\frac{p}{n+1}}.
\end{equation*}
Equality holds if and only if $K$ and $L$ are dilates.
\end{theorem}

\begin{remark}
When $p=1$, the reversed Brunn-Minkowski
inequality was established by Fillastre (see Theorem 5.5 in \cite{FF13}).
\end{remark}

Then, we proposed the  $L_p$ Minkowski problem for Fuchsian convex bodies (see Problem \ref{LpM} in Section 3) which is
equivalent to solve the following Monge-Amp\`ere type equation
on $\mathbb{H}^n/ G$ in smooth setting (see Equation \eqref{eqr-org-p} in Section 3)
\begin{equation}\label{Mp}
(-h)^{1-p}\mbox{det}(D^2 h-h I)=f,
\end{equation}
where $f$ is a given smooth function on $\mathbb{H}^n/ G$.

Our first result concerns solutions to $L_p$ Minkowski problem for Fuchsian convex bodies in the subcritical case.

\begin{theorem}\label{theorem-1-1-1}
Let $p<n+1$ and $f$ be a positive smooth function on $\mathbb H^n/G$. Then there exists a
unique strictly convex solution $h$ of Equation \eqref{Mp}, where the strict convexity means that
$$D^2 h-hI>0 \quad \mbox{on}~\mathbb H^n/G.$$
\end{theorem}

\begin{remark}
The Minkowski problem $p=1$ in the Fuchsian setting was studied by Oliker
and Simon \cite{OS83}.
\end{remark}

For the critical exponent $p=n+1$, Equation \eqref{Mp} is invariant under dilations.
We obtain the following result.

\begin{theorem}\label{theorem-1-1-2}
Let $f$ be a positive smooth function on $\mathbb H^n/G$. Then there exists a
unique positive constant $\gamma$ such that the equation
\begin{equation}\label{eqr-org-p-1}
\det(D^2h-hI)=\gamma (-h)^n f
\end{equation}
admits a unique  strictly convex solution $h$ up to dilations.
\end{theorem}

For the supercritical case, we establish the existence result.

\begin{theorem}\label{theorem-1-1-3}
Let $p>n+1$ and $f$ be a positive smooth function on $\mathbb H^n/G$.
Then there exists a strictly convex solution $h\in C^{\infty}(\mathbb H^n/G)$ of Equation \eqref{Mp}.
\end{theorem}

\begin{remark}
For the supercritical case $p>n+1$, we conjecture that the uniqueness of solutions fails.
\end{remark}

The paper is organized as follows.
In Sec. 2, we provide an introduction to Brunn-Minkowski theory for Fuchsian convex bodies.
In Sec. 3, we develop $L_p$ Brunn-Minkowski theory for Fuchsian convex bodies.
Smooth solutions to $L_p$ Minkowski problem are treated in Sec. 4-6.

%%%%%%%%%%%%%%%%%%%%%%%%%%%%%%%%%%%%%%%%%%%%%%%%%%%%%%%%%%%%%%%%%%%%%%%%%%%%%%%%%
%%%%%%%%%%%%%%%%%%%%%%%%%%%%%%%%%%%%%%%%%%%%%%%%%%%%%%%%%%%%%%%%%%%%%%%%%%%%%%%%%
\section{Brunn-Minkowski theory for Fuchsian convex bodies}
%%%%%%%%%%%%%%%%%%%%%%%%%%%%%%%%%%%%%%%%%%%%%%%%%%%%%%%%%%%%%%%%%%%%%%%%%%%%%%%%%
%%%%%%%%%%%%%%%%%%%%%%%%%%%%%%%%%%%%%%%%%%%%%%%%%%%%%%%%%%%%%%%%%%%%%%%%%%%%%%%%%

In this section, we give an introduction to the geometry of Fuchsian convex bodies
in the Minkowski space formulated by
Fillastre \cite{FF13}.

\subsection{Fuchsian convex bodies}

We consider the Minkowski space $\mathbb{R}^{n, 1}$, namely $\mathbb{R}^{n+1}$
equipped with the Minkowski inner product
\begin{equation*}
\langle X, Y\rangle=\sum_{i=1}^{n}x_i y_i-x_{n+1}y_{n+1}.
\end{equation*}
A nonzero vector $X \in \mathbb{R}^{n, 1}$ is said to be
spacelike, timelike, or null if $\langle X, X\rangle>0$, $<0$ or
$=0$ respectively. Let
$$E_{n+1}=(0, \cdot \cdot \cdot, 0, 1) \in \mathbb{R}^{n, 1}.$$
A timelike vector $X$ is called future directed if its $(n+1)$-th component is positive, or
equivalently if $\langle X, E_{n+1}\rangle<0$.
We denote by $\mathbb{F}^{n, 1}$ the interior of the future cone of the origin
\begin{eqnarray*}
\mathbb{F}^{n, 1}
=\left\{X \in \mathbb{R}^{n,1}
\ \middle| \langle X, X\rangle<0, \
\langle X, E_{n+1}\rangle<0
\right\}
\end{eqnarray*}
and by $\mathrm{O}_+(\mathbb{R}^{n,1})$ the future preserved Lorentz group
\begin{eqnarray*}
&&\mathrm{O}_+(\mathbb{R}^{n,1})
\\&=&\left\{
\text{linear }T:\mathbb{R}^{n,1}\to\mathbb{R}^{n,1}
\ \middle|\
\langle TX,TY\rangle=\langle X,Y\rangle,\
\forall X,Y\in\mathbb{R}^{n,1},\
\langle TE_{n+1},E_{n+1}\rangle<0
\right\}
\end{eqnarray*}

The hyperbolic space $\mathbb{H}^n$ embeds naturally into $\mathbb{R}^{n+1}$
as the future timelike unit sphere, that is
\begin{equation*}
\mathbb{H}^n=\{X: \langle X, X\rangle=-1, \ x_{n+1}>0\}.
\end{equation*}

We recalled the definition of Fuchsian convex bodies (Definition 2.1 in \cite{FF13}).

\begin{definition}
(1) A Fuchsian group $G$ is a subgroup of the future preserved Lorentz group
$\mathrm{O}_+(\mathbb{R}^{n,1})$, acting freely cocompactly on $\mathbb{H}^n$
(i.e. $\mathbb{H}^n/ G$ is a compact manifold).

(2) A Fuchsian convex body is the data of a convex closed proper subset $K$ of $\mathbb{F}^{n, 1}$,
together with a Fuchsian group $G$, such that $G K=K$. A $G$-convex body is a Fuchsian
convex body with Fuchsian group $G$. We denote the space of all $G$-convex bodies by $\mathcal{K}_{G}$.

(3) A Fuchsian convex surface is the boundary of a Fuchsian convex body.
\end{definition}

Fillastre showed that a $G$-convex body $K$ is future convex
(1) through each boundary point there is a support plane;
(2) all support planes are space-like;
(3) $K$ is contained in the future side of its support planes (see Lemma 2.2 in \cite{FF13}).

Then, the support function of a $G$-convex body was introduced. (See Subsection 2.3 in \cite{FF13}).

\begin{definition}
Let $K$ be a $G$-convex body. The support function $h: \mathbb{F}^{n, 1}\rightarrow \mathbb{R}$ of $K$ is
\begin{equation*}
h(x)=\sup\{\langle X, x\rangle | X \in K\}.
\end{equation*}
It is clearly a negative function on $\mathbb{F}^{n, 1}$.
\end{definition}

It is straightforward from
the definition that the support function is sublinear and $G$-invariant.

The (Minkowski) addition of two sets
$A, B \in \mathbb{R}^{n, 1}$ is defined as (see Subsection 2.4 in \cite{FF13})
\begin{equation*}
A+B:=\{a+b| a \in A, b \in B\}.
\end{equation*}
It is well-known that the sum of two $G$-convex bodies is also a $G$-convex body
and the space $\mathcal{K}_{G}$ of $G$-convex bodies is invariant under the addition. Note also
that $\mathcal{K}_{G}$ is invariant under multiplication by positive scalars. It is straightforward
to check that support functions behave well under these operations:
\begin{equation*}
h_{K+L}=h_K+h_L, \quad K, L \in \mathcal{K}_{G},
\end{equation*}
\begin{equation*}
h_{\lambda K}=\lambda h_K, \quad \lambda>0, \ K \in \mathcal{K}_{G}.
\end{equation*}

\subsection{Reversed Brunn-Minkowski inequality for Fuchsian convex bodies}

Let $K \in \mathcal{K}_G$. Its covolume $\mathrm{covol}(K)$ (see Subsection 2.4 in \cite{FF13})
is the volume of $(\mathbb{F}^n \setminus K)/G$
(for the Lebesgue measure of $\mathbb{R}^{n+1}$). It is a finite positive number and it satisfies that
\begin{equation*}
\mathrm{covol}(\lambda K)=\lambda^{n+1}\mathrm{covol}(K), \quad
K\subset L\Rightarrow \mathrm{covol}(K)\geq \mathrm{covol}(L).
\end{equation*}

Fillastre established reversed Brunn-Minkowski inequality (see Theorem 5.5 in \cite{FF13}).

\begin{theorem}\label{RBMI}
For any $K, L \in \mathcal{K}_{G},$ we have
\begin{equation*}
\mathrm{covol}(K+L)^{\frac{1}{n+1}}\leq \mathrm{covol}(K)^{\frac{1}{n+1}}+\mathrm{covol}(L)^{\frac{1}{n+1}}.
\end{equation*}
\end{theorem}

\subsection{Minkowski problem for Fuchsian convex bodies}

Let $K \in \mathcal{K}_G$. Assume that the boundary of $\partial K$ is a $C^2$
hypersurface and if the Gauss map is a $C^1$-homeomorphism from the boundary of
$K$ to $\mathbb{H}^n$. By calculus of variation of covolume of $K$, we have (see Subsection 3.1 in \cite{FF13})
\begin{equation*}
\frac{d}{d t}\bigg|_{t=0}\mathrm{covol}(K+tL)=-\int_{\mathbb{H}^{n}/G}h_{L} d S_{K}.
\end{equation*}
where $S_{K}$ is surface area measure of $K$. Thus, we can ask the following Minkowski problem:

\begin{pro}\label{MP}
Given a a measure $\mu$ on $\mathbb{H}^{n}/ G$ , find
the necessary and sufficient conditions for the existence of a $K \in
\mathcal{K}_G$ such that
\begin{equation*}
d S_{K}=\mu.
\end{equation*}
\end{pro}

Let $K$ be a $G$-convex body, we say the Fuchsian convex surface
$\partial K$ is strictly convex if $\partial K$ is smooth
and its principle curvatures are positive.
In this case, its future-directed Gauss map
$$\nu: \partial K \longrightarrow \mathbb{H}^n$$
is diffeomorphism and we can use its inverse to parametrize $\partial K$. Writing $X(x)$ for the point of $\partial K$ whose
future-directed unit normal is $x\in\mathbb{H}^n$, its support
function $h: \mathbb{H}^n\rightarrow \mathbb{R}$ takes
\begin{equation}\label{eq:support-hypersurface}
h(x)=\langle X(x), x\rangle.
\end{equation}
Since $\partial K$ is $G$-invariant and the Gauss map is $G$-equivariant, $h$ is
$G$-invariant and therefore descends to a function on
$\mathbb{H}^n/G$.

Using the image of Gauss map to reparameterize the hypersurface $\partial K$,
then the position vector of $\partial K$ can be recovered by its support function,
\begin{equation*}
X=h x+D h\in\mathbb{R}^{n,1},
\end{equation*}
where $D$ is the Levi-Civita connection of the standard metric $\sigma$ of $\mathbb{H}^n$.
Thus,
\begin{equation}\label{GE}
\langle X, X\rangle=|D h|^2-h^2<0
\end{equation}
and the principle radii of $\partial K$
(the reciprocal of principle curvatures) is the the eigenvalues
of the following tensor
$D^2h-hI$
and the area element of $\partial K$ satisfy (see Subsection 3.3 in \cite{FF13})
\begin{equation*}
d S_{K}=\det (D^2h-h I) d \sigma.
\end{equation*}
Therefore, in smooth setting $\mu=f d\sigma$, Problem \ref{MP} is equivalent to solving Monge-Amp\`ere equation
\begin{equation*}
\det(D^2h-h I)=f.
\end{equation*}
This PDE problem is solved in the smooth case (see Theorem 3.4 in \cite{OS83}).

\section{$L_p$ Brunn-Minkowski theory for Fuchsian convex bodies}

In this section, we will develop $L_p$ Brunn-Minkowski theory for Fuchsian convex bodies following
the line of the $L_p$ Brunn-Minkowski theory for Euclidean convex bodies
introduced by Lutwak \cite{Lu-1}. First, we will
introduce Firey $p$-sums for Fuchsian convex bodies.

\subsection{Firey $p$-sums}

We recall the reversed Minkowski inequality (see Theorem 2 in subsection 2.9 \cite{Mit}).

\begin{lemma}\label{RMI}
Let $a_k\geq 0$, $b_k\geq 0$ for $0<p<1$, then
\begin{equation*}
\Big(\sum_{k=1}^{n}a_{k}^{p}\Big)^{\frac{1}{p}}+\Big(\sum_{k=1}^{n}b_{k}^{p}\Big)^{\frac{1}{p}}
\leq \Big(\sum_{k=1}^{n}(a_k+b_{k})^{p}\Big)^{\frac{1}{p}}.
\end{equation*}
Equality holds if and only if there exists a constant such that $a_i=\lambda b_i$ for all $1\leq i\leq n$.
\end{lemma}

Let $K$ and $L$ be two $G$-convex bodies with the support functions $h_K$ and $h_L$.
Then for $0<p<1$, using Lemma \ref{RMI}, it is easy to see that
\begin{equation}\label{PS}
-[(-h_{K})^p+(-h_{L})^p]^{\frac{1}{p}}
\end{equation}
is positively homogeneous of degree one, sublinear and $G$-invariant.
Thus, \eqref{PS} is the support function of some $G$-convex body which we denote by $K+_{p} L$, i.e.
\begin{equation*}
K+_{p} L:=\bigcap_{x \in \mathbb{F}^{n ,1}}\Big\{X \Big| \langle X, x\rangle\leq -[(-h_{K})^p+(-h_{L})^p]^{\frac{1}{p}}\Big\}
\end{equation*}

\begin{lemma}\label{p0}
For any $K, L \in \mathcal{K}_{G}, \forall t \in [0, 1]$ and $0<p<1$, we have
\begin{equation*}
K+_{p}L\subseteq K+L,
\end{equation*}
with equality if and only if $K=L$.
\end{lemma}

\begin{proof}
Using Lemma \ref{RMI}, the function of $K+_{p}L$ satisfies that
\begin{eqnarray*}
h_{K+_{p}L}&=&-\Big([-h_{K}]^p+[-h_{L}]^p\Big)^{\frac{1}{p}}
\\&\leq&h_{K}+h_{L}
\\&=&h_{K+L}
\end{eqnarray*}
Equality holds in the second line if and only if $h_K(x)=h_L(x)$ for all
$\mathbb{F}^{n, 1}$ and therefore if and only if $K=L$.
\end{proof}

\subsection{$L_p$ Brunn-Minkowski inequality for Fuchsian convex bodies}

We will prove $L_p$ reversed Brunn-Minkowski inequality.

\begin{theorem}\label{pRIMI}
For any $K, L \in \mathcal{K}_{G}$ and $0<p<1$, we have
\begin{equation*}
\mathrm{covol}(K+_{p}L)^{\frac{p}{n+1}}\leq \mathrm{covol}(K)^{\frac{p}{n+1}}+\mathrm{covol}(L)^{\frac{p}{n+1}}.
\end{equation*}
Equality holds if and only if $K$ and $L$ are dilates.
\end{theorem}

\begin{proof}
After scaling, we can assume that
\begin{equation*}
\mathrm{covol}(K)=\mathrm{covol}(L)=\frac{1}{2}.
\end{equation*}
Then, it is sufficient to prove that
\begin{equation*}
\mathrm{covol}(K+_{p}L)\leq 1.
\end{equation*}
Using Lemma \ref{p0} and reversed Brunn-Minkowski inequality (Theorem \ref{RBMI}), we obtain that
\begin{equation*}
\mathrm{covol}(K+_{p}L)\leq \mathrm{covol}(K+L)\leq1.
\end{equation*}
So, we complete the proof.
\end{proof}

\subsection{$L_p$ Minkowski problem for Fuchsian convex bodies}

Let $K \in \mathcal{K}_G$ and $0<p<1$. Assume that the boundary of $\partial K$ is a $C^2$
hypersurface and if the Gauss map is a $C^1$-homeomorphism from the boundary of
$K$ to $\mathbb{H}^n$. By calculus of variation of covolume of $K$, we get $L_p$ mixed covolume
\begin{equation*}
\frac{n+1}{p}\mathrm{covol}_p(K, L):=\frac{d}{d t}\bigg|_{t=0}\mathrm{covol}(K+_ptL)
=\frac{1}{p}\int_{\mathbb{H}^{n}/G}(-h_{L})^{p} d S_{p, K},
\end{equation*}
where $K+_ptL$ is a $G$-convex body with the support function
\begin{equation*}
-\Big([-h_{K}]^p+t[-h_{L}]^p\Big)^{\frac{1}{p}}
\end{equation*}
and $S_{p, K}=(-h)^{1-p}_{K}S_{K}$ is $p$-surface area measure of $K$. Thus, we can ask the following Minkowski problem:

\begin{pro}[$L_p$ Minkowski problem]\label{LpM}
Given a finite Borel measure $\mu$ on $\mathbb{H}^n/G$, find
the necessary and sufficient conditions for the existence of a $K \in
\mathcal{K}_G$ such that
$$S_{p, K}=\mu.$$
\end{pro}

If $d\mu=f\,d\sigma$ with a positive and smooth function $f$, the  $L_p$ Minkowski problem is
equivalent to solve the following Monge-Amp\`ere type equation on $\mathbb{H}^n/ G$
\begin{equation}\label{eqr-org-p}
(-h)^{1-p}\mbox{det}(D^2 h-h I)=f.
\end{equation}

The following theorem gives $L_p$ reversed Minkowski inequality.

\begin{theorem}\label{pRIMI}
For any $K, L \in \mathcal{K}_{G},$ we have for $0<p<1$
\begin{equation*}
\mathrm{covol}_p(K, L)\leq \mathrm{covol}(K)^{\frac{n+1-p}{n+1}}\mathrm{covol}(L)^{\frac{p}{n+1}}.
\end{equation*}
Equality holds if and only if $K$ and $L$ are dilates.
\end{theorem}

\begin{proof}
From $L_p$ reversed Brunn-Minkowski inequality \eqref{pRIMI}
\begin{equation*}
f(t)=\mathrm{covol}(K+_{p}tL)^{\frac{p}{n+1}}
-\mathrm{covol}(K)^{\frac{p}{n+1}}-t\mathrm{covol}(L)^{\frac{p}{n+1}}
\end{equation*}
is nonpositive. Thus, $\frac{d f}{d t}|_{t=0}\leq 0$ which gives that
\begin{equation*}
\mathrm{covol}(K)^{\frac{p}{n+1}-1}\mathrm{covol}_p(K, L)\leq \mathrm{covol}(L)^{\frac{p}{n+1}}.
\end{equation*}
So, we complete the proof.
\end{proof}

\begin{corollary}\label{uqi}
For any $K, L \in \mathcal{K}_{G},$ if we have for $0<p<1$
\begin{equation*}
d S_{p, K}=d S_{p, L},
\end{equation*}
then $K$ and $L$ are dilates.
\end{corollary}

\begin{proof}
By the definition, we have
\begin{equation*}
\frac{n+1}{p}\mathrm{covol}_p(K, L)=\frac{1}{p}\int_{\mathbb{H}^{n}/G}(-h_{L})^{p} d S_{p, K}.
\end{equation*}
Since
\begin{equation*}
d S_{p, K}=d S_{p, L},
\end{equation*}
we obtain
\begin{equation*}
\mathrm{covol}_p(K, L)=\mathrm{covol}(K).
\end{equation*}
After scaling, we can assume $\mathrm{covol}(K)=\mathrm{covol}(L)$.
Thus,
\begin{equation*}
\mathrm{covol}_p(K, L)=\mathrm{covol}(K)^{\frac{n+1-p}{n+1}}\mathrm{covol}(L)^{\frac{p}{n+1}}.
\end{equation*}
Equality holds in $L_p$ reversed Minkowski inequality. Thus, $K=L$.
\end{proof}

\section{$L_p$ Minkowski problem of Fuchsian convex bodies for $p<n+1$}

In this section, we will derive the a priori estimates and establish the existence and
uniqueness of solutions to Equation \eqref{Mp} in subcritical case $p<n+1$.

%%%%%%%%%%%%%%%%%%%%%%%%%%%%%%%%%%%%%%%%%%%%%%%%%%%%%%%%%%%%%%%%%%%%%%%%%%%%%%%%%
\subsection{\textbf{The a Prior Estimates}}
%%%%%%%%%%%%%%%%%%%%%%%%%%%%%%%%%%%%%%%%%%%%%%%%%%%%%%%%%%%%%%%%%%%%%%%%%%%%%%%%%

We will first establish $C^0$ and $C^1$ estimates.

\begin{theorem}\label{c0-esti-20261}
Let $f$ be a smooth positive function on $\mathbb{H}^n /G$. Suppose
that $h\in C^2(\mathbb{H}^n /G)$ is a strictly convex solution 
of Equation \eqref{eqr-org-p}. Then we have for $p<n+1$,
$$-(\max_{ \mathbb{H}^n/G} f)^{\frac{1}{n+1-p}}\leq h \leq -(\min_{ \mathbb{H}^n/G} f)^{\frac{1}{n+1-p}} ,\quad \forall \ x \in \mathbb{H}^n/G.$$
\end{theorem}

\begin{proof}
Assume $h$ achieves its minimum at some  $x_0\in \mathbb{H}^n/G$, then
we have the  matrix  $\{h_{ij}\}$ is non-negative definite at $x_0$. Then the support function  $h$ satisfies
$$h_{ij}(x_0)-h(x_0)\delta_{ij}\geq -h(x_0)\delta_{ij}.$$
Thus, at $z_0$
$$\max_{x\in \mathbb{H}^n/ G} f\geq f={-h}^{1-p} \det (h_{ij}-h\delta_{ij})\geq (-h)^{n+1-p}.$$
Similarly, we can obtain
$$\min_{x\in \mathbb{H}^n/G} f \leq (-h)^{n+1-p}(x), \quad \forall \ x \in \mathbb{H}^n/ G.$$
So, we complete the proof.
\end{proof}

\begin{theorem}\label{c1-estimate-1}
Let $f$ be a smooth positive function on $\mathbb{H}^n /G$.
Suppose that $h\in C^2(\mathbb{H}^n /G)$ is a strictly convex solution
of Equation \eqref{eqr-org-p}. Then, then there exists constants $C$ depending on $\max_{ \mathbb{H}^n/ G} f$ such that
$$|D h(x)|\leq C, \quad \forall \ x\in \mathbb{H}^n/ G.$$
\end{theorem}

\begin{proof}
By the inequality \eqref{GE}, we have
$$|D h(x)|\leq h(x),  \quad \forall \ x\in \mathbb{H}^n/ G,$$
combining with Proposition \ref{c0-esti-20261}, then
$$|D h(x)| \leq C.$$
\end{proof}

In order to obtain $C^2$ estimates, we recalled
the following lemma (Lemma 5 in \cite{BCD-17}):
\begin{lemma}\label{9080ii}
Suppose that $\tau$ is a  symmetric $(0, 2)$-tensor on a manifold $M$ with a  metric $g$. Let $\nabla$ be the Levi-Civita connection of $g$. Suppose the largest eigenvalue $\lambda_1$ of $h$ with respect to the metric $g$ has multiplicity $m$ at $x\in M$. Then for any smooth function $\varphi$ such that $\varphi \geq \lambda_1$ everywhere and $\lambda_1=\varphi$ at $x$. Then, we have at $x$
\begin{equation}
\begin{cases}
\delta_{kl} \cdot \nabla_i \varphi = \nabla_i \tau_{kl}, \quad 1\leq k, l\leq m\\
\nabla_i\nabla_i \varphi\geq \nabla_i\nabla_i \tau_{11}+ 2\sum_{q>m} \frac{\tau_{1pi}^2}{\lambda_1-\lambda_q}
\end{cases}
\end{equation}
for any $i=1, \cdots, n$. In other words, we have
\begin{equation*}
\delta_{kl} \cdot \lambda_{1,i}= \nabla_i \tau_{kl}~\quad~\mbox{for}~1\leq k, l\leq m,
\end{equation*}
and
\begin{equation*}
\lambda_{1,ii} \geq \nabla_i\nabla_i \tau_{11}+2 \sum_{q>m} \frac{\tau_{1qi}^2}{\lambda_1-\lambda_q}
\end{equation*}
in the viscosity sense.
\end{lemma}

We also recall a standard formula for the second derivatives of a symmetric function of the
eigenvalues of a symmetric matrix.

\begin{lemma}\label{Gao0}
If $W=(w_{ij})$ is a symmetric real matrix, $\lambda_i=\lambda_i(W)$
is one of the eigenvalues ($i = 1, \cdots, n$) and
$F=F(W)=f(\lambda(W))$ is a symmetric function of $\lambda_1, \cdots,
\lambda_n$, then for any real symmetric matrix $A= (a_{ij})$, we
have the following formulas:
\begin{eqnarray}\label{Pre-2}
\frac{\partial^2 F}{\partial w_{ij}\partial
w_{st}}a_{ij}a_{st}=\frac{\partial^2 f}{\partial\lambda_p
\partial\lambda_q}a_{pp}a_{qq}+2\sum_{p<q}\frac{\frac{\partial
f}{\partial \lambda_p}-\frac{\partial f}{\partial
\lambda_q}}{\lambda_p-\lambda_q}a^{2}_{pq}.
\end{eqnarray}
Moreover, if $f$ is concave and $\lambda_1\geq \lambda_2\geq \cdots
\geq \lambda_n$, we have
\begin{eqnarray}\label{Pre-3}
\frac{\partial f}{\partial \lambda_1}(\lambda)\leq \frac{\partial
f}{\partial \lambda_2}(\lambda)\leq \cdots \leq \frac{\partial
f}{\partial \lambda_n}(\lambda).
\end{eqnarray}
\end{lemma}
\begin{proof}
See Lemma 3.2 in  \cite{And94} for the proof of
\eqref{Pre-2} and Lemma 2.2 in \cite{And94} for the proof
\eqref{Pre-3}.
\end{proof}

Denote
\begin{equation*}
\begin{split}
F=\mbox{det}^{\frac{1}{n}}(D^2h-hI),\quad \tau_{ij}=h_{ij}-h\delta_{ij} \quad
F^{ij}=\frac{\partial F }{\partial \tau_{ij}}, \quad F^{ij,rs}=\frac{\partial^2 F}{\partial \tau_{ij} \tau_{rs}}.
\end{split}
\end{equation*}
Then the equation \eqref{Mp} can be written as
\begin{equation}\label{eqr-org-0}
\begin{split}
F(h, D^2 h)=\widetilde{f},
\end{split}
\end{equation}
where $\widetilde{f}=(-h)^{\frac{p-1}{n}}f^{\frac{1}{n}}$.

\begin{theorem}\label{c2-esti-20261}
Let $f$ be a smooth positive function on $\mathbb{H}^n /G$. Suppose that $h\in C^4(\mathbb{H}^n /G)$ 
is a strictly convex solution of Equation \eqref{Mp}, then there exists constant $C$ depending  on $\min_{\mathbb{H}^n /G} f$,
$ \|f\|_{C^2(\mathbb{H}^n /G)}$, $\min_{\mathbb{H}^n /G} u$, $\|h\|_{C^0(\mathbb{H}^n /G)}$ and $n$ such that
$$|D^2 h(x)|\leq C, \quad \forall \ x\in \mathbb{H}^n/G.$$
\end{theorem}
\begin{proof}
Since $u>0$,  we consider the following test function
$$P(x):=\ln \lambda_1 + \alpha \ln (-h),$$
where is the biggest eigenvalue of the  symmetric $(0, 2)$-tensor
$\tau_{ij}=h_{ij}-h\sigma_{ij}$, $\alpha$ is a constant which will be determined later.
Suppose $P$ attains its maximum value at $x_0\in \mathbb{H}^n/ G$. Rotating the coordinates around $x_0$,  we diagonalize the metric $\sigma_{ij}=\delta_{ij}$ and $\{h_{ij}\}$. Thus,
$$\tau_{ij}=(h_{ii}-h)\delta_{ij}.$$
Without loss of generality, we may assume $\lambda_1(x_0)$ has multiplicity $m$ and
$$\lambda_1=\lambda_2=\cdots=\lambda_m>\lambda_{m+1}\geq \cdots \geq \lambda_n\quad \mbox{at}~x_0.$$
By  Lemma \ref{9080ii}, we have
\begin{equation}\label{90-98735}
\begin{cases}
\lambda_{1,i}= \tau_{11, i}~\quad~~, 1\leq i\leq n\\
\lambda_{1,ii} \geq \tau_{11, ii}+2 \sum_{q>m} \frac{\tau_{1qi}^2}{\lambda_1-\lambda_q}, \quad 1\leq i\leq n
\end{cases}
\end{equation}
in the viscosity sense.  In the following, we will do a standard computation at $x_0$.
Note that in the following estimates the letter $C$ denotes a generic constant
which is allowed to depend only on the known data of the problem, i.e.
$n$, $\min f$, $\max f$ and which may change from line to line.
Differentiating $P$ at $x_0$ twice, we get
\begin{equation}\label{0090998}
0=\frac{\lambda_{1,i}}{\lambda_1}+\frac{\alpha h_i}{h}
\end{equation}
and
\begin{equation}
0\geq \frac{\lambda_{1,ii}}{\lambda_1}-\frac{\lambda_{1,i}^2}{\lambda_1^2}
+\frac{\alpha h_{ii}}{h}- \frac{\alpha h_i^2}{h^2}.
\end{equation}
Combining with \eqref{90-98735} and \eqref{0090998}, we have
\begin{eqnarray}\label{gfeere}
0&\geq& F^{ii}P_{ii} \nonumber\\
&\geq& -\frac{\alpha \widetilde{f}}{u}+\alpha \sum_i F^{ii}  +\frac{F^{ii} \tau_{11, ii}}{\lambda_1} + 2 \sum_{q>m} \frac{F^{ii}\tau_{1q,i}^2}{(\lambda_1-\lambda_q)\lambda_1}- (1+\frac{1}{\alpha})\frac{F^{ii} \tau_{11, i}^2}{\lambda_1^2}\nonumber\\
&\geq& -\frac{\alpha \widetilde{f}}{u}+\alpha \sum_i F^{ii}  +\frac{F^{ii} \tau_{11, ii}}{\lambda_1} + 2 \sum_{q>m} \frac{F^{11}\tau_{1q,1}^2}{(\lambda_1-\lambda_q)\lambda_1}- (1+\frac{1}{\alpha})\frac{F^{ii} \tau_{11, i}^2}{\lambda_1^2}.
\end{eqnarray}

Differentiating Equation \eqref{eqr-org-0} twice gives
\begin{eqnarray}\label{009434}
 \widetilde{f}_{11}&=& F^{ij,rs}\tau_{ij,1}\tau_{rs, 1} +F^{ii} \tau_{ii,11}\nonumber\\
&\leq& \sum_{i\neq j} F^{ii, jj}\tau_{ii,1}\tau_{jj, 1} +2\sum_{i>j}\frac{F^{ii}-F^{jj}}{\lambda_i-\lambda_j} \tau_{1i,j}^2+F^{ii} \tau_{11,ii}+ \lambda_1 \sum_i F^{ii}- \widetilde{f}\nonumber\\
&\leq& \sum_{i\neq j} F^{ii,jj}\tau_{ii,1}\tau_{jj, 1} -2\sum_{q>m}\frac{F^{qq}-F^{11}}{\lambda_1-\lambda_q} \tau_{1q,1}^2+F^{ii} \tau_{11,ii}+ \lambda_1 \sum_i F^{ii}- \widetilde{f},
\end{eqnarray}
here we use the fact $\tau_{1q,1}=0$ for $1<q\leq m$ (by Lemma \ref{9080ii}) and the following Ricci identity on $\mathbb{H}^{n}$
$$\tau_{ij,k} = \tau_{ki, j} = \tau_{jk,i},\quad \tau_{ii; jj}=\tau_{jj;ii}+\tau_{jj}-\tau_{ii}.$$
Since $|Dh| \leq |h|$, a direct computation then gives
\begin{equation}\label{03refdf00}
\widetilde{f}_{11} =\left[u^{\frac{p-1}{n}}f^{\frac{1}{n}}\right]_{11}\geq \frac{p-1}{n} \frac{\widetilde{f}\lambda_1}{h}
-C \widetilde{f},
\end{equation}
where $C$ depending on $n, p, \min f$ and $\|f\|_{C^2}$. Note that
\begin{equation}\label{03refdf}
\tau_{11,i}=\tau_{1i,1}=0 \quad \mbox{for}~ 1< i\leq m.
\end{equation}
 Plugging \eqref{009434} \eqref{03refdf00} and  \eqref{03refdf} into  \eqref{gfeere} , assuming $\alpha>1$, we have
\begin{eqnarray}\label{gfeere09090}
0&\geq& \frac{\alpha \widetilde{f}}{h}+(\alpha-1) \sum_i F^{ii} +\frac{\widetilde{f}+\widetilde{f}_{11}}{\lambda_1} -\frac{1}{\lambda_1}\sum_{i\neq j} F^{ii,jj}\tau_{ii,1}\tau_{jj, 1} \nonumber\\
&&-(1+\frac{1}{\alpha})\frac{F^{11} \tau_{11, 1}^2}{\lambda_1^2}\nonumber\\
&\geq&(\alpha+\frac{p-1}{n})\frac{\widetilde{f}}{h}+(\alpha-1) \sum_i F^{ii}
-(\alpha+\alpha^2)\frac{\widetilde{f} |D h|^2 }{n\lambda_1 h^2}-\frac{C\widetilde{f}}{\lambda_1}\nonumber\\
&\geq&(\alpha+\frac{p-1}{n})\frac{\widetilde{f}}{h}+(\alpha-1) \sum_i F^{ii} -(\frac{\alpha+\alpha^2}{n} +C)\frac{\widetilde{f} }{\lambda_1}, \nonumber
\end{eqnarray}
since $F^{ii}=\frac{F}{n\lambda_i}$. Note that $\lambda_1\geq \cdots\geq \lambda_n>0$, then
$$\lambda^{n-1}_n\leq \lambda_2\cdots\lambda_n=\frac{\widetilde{f}^n}{\lambda_1},$$
which implies $\frac{1}{\lambda_n}\geq \widetilde{f}^{-\frac{n}{n-1}}\lambda_1^{\frac{1}{n-1}}$ and
$$\sum_{i}F^{ii}=\frac{\widetilde{f}}{n}\sum_{i}\frac{1}{\lambda_i}\geq \frac{\widetilde{f}}{n\lambda_n}\geq \frac{1}{n} \widetilde{f}^{-\frac{1}{n-1}} \lambda_1^{\frac{1}{n-1}}.$$
Combiming with \eqref{gfeere09090}, we have
$$-(\alpha+\frac{p-1}{n})\frac{\widetilde{f}^{1+\frac{1}{n-1}}}{h}+(\frac{\alpha+\alpha^2}{n} +C)\frac{\widetilde{f}^{1+\frac{1}{n-1}} }{\lambda_1}\geq \frac{\alpha-1}{n} \lambda_1^{\frac{1}{n-1}} .$$
Hence $\lambda_1\leq C$ and the proof is completed.
\end{proof}

%%%%%%%%%%%%%%%%%%%%%%%%%%%%%%%%%%%%%%%%%%%%%%%%%%%%%%%%%%%%%%%%%%%%%%%%%%%%%%%%%
%%%%%%%%%%%%%%%%%%%%%%%%%%%%%%%%%%%%%%%%%%%%%%%%%%%%%%%%%%%%%%%%%%%%%%%%%%%%%%%%%
\subsection{\textbf{Existence and uniqueness of Solutions}}
\quad

\begin{theorem}\label{32148}
Let $f$ be a smooth positive function on $\mathbb{H}^n /G$.
Then the strictly convex solution of Equation \eqref{eqr-org-p} is unique if $p<n+1$.
\end{theorem}
\begin {proof}
Suppose $h_{1}$ and $h_{2}$ are two strictly convex solutions of Equation \eqref{eqr-org-p}. Consider the function $G=\frac{h_{1}}{h_{2}}$ and assume $G$ attains its maximum at a point $x_{0}\in \mathbb{H}^{n}/G$. Then at $x_{0}$
\begin{equation*}
\begin{split}
0=D \log G=\frac{D h_{1}}{h_{1}}-\frac{D h_{2}}{h_{2}}
\end{split}
\end{equation*}
and
\begin{equation*}
\begin{split}
0&\geq D^{2}\log G=\frac{D^{2} h_{1}}{h_{1}}-\frac{D^{2} h_{2}}{h_{2}},
\end{split}
\end{equation*}
which implies  $h_{1}^{-1}(D^{2}h_1-h_1 I)\leq h_{2}^{-1}(D^{2}h_{2}-h_2 I)$. By the monotonicity of $\det$ on the convex cone, we obtain
\begin{equation*}
\begin{split}
\det\left(-h_{1}^{-1}(D^{2}h_1-h_1 I)\right)
\geq
\det\left(-h_{2}^{-1}(D^{2}h_2-h_2 I)\right).
\end{split}
\end{equation*}
Therefore,
\begin{equation*}
\begin{split}
1=\frac{(-h_1)^{1-p}\det(D^{2}h_1-h_1 I)}{(-h_2)^{1-p}\det(D^{2}h_2-h_2 I)}\geq \frac{(-h_1)^{n+1-p}}{(-h_2)^{n+1-p}}.
\end{split}
\end{equation*}
The condition $p<n+1$  yields $G(x_{0})=\max_{\mathbb{H}^{n}}G \leq 1$.
A similar argument shows $\min _{\mathbb{H}^{n}}G\geq1$, hence, $h_{1}\equiv h_{2}$.
\end {proof}

\begin {proof}[\textbf{{Proof of Theorem 1.1.}}]
We consider the following equation
\begin{equation}\label{32147}
\begin{split}
L(u):=\det (D^2 h-hI)-(-h)^{p-1}\left((1-t)+t f\right)=0.
\end{split}
\end{equation}

We define the set $S$ as follows:
$$S = \left\{ t \in [0, 1] \ |\ \text{equation}\, \eqref{32147}\text{ has a strictly convex solution } h_t \right\}.$$

Clearly, $S$ is nonempty, since $u_{0}\equiv-1$ is a strictly convex solution of Equation \eqref{32147} for $t=0$. It remains to show that $S$ is both open and closed.

To prove that $S$ is open, we find that the linearized operator of $L$ at $h$
\begin{equation*}
\begin{split}
L_{h}(v)=& F^{ij}(v_{ij}-\delta_{ij} v)+(p-1) (-h)^{p-2} \left((1-t)+t f\right)v.
\end{split}
\end{equation*}
is invertible if $p<n+1$, where $F^{ij}=\frac{\partial \det(\tau_{ij})}{\partial \tau_{ij}}$.
Therefore, by the implicit function theorem, $S$ is open.

Next, we show that $S$ is closed. Let $\{t_i\}_{i=1}^\infty\subset S$ be a sequence such that $t_i\to t_0$, and
let $h_{t_i}$ be a strictly  convex solution of Equation \eqref{32147} corresponding to $t=t_i $.
By Theorem \ref{c0-esti-20261},  \ref{c1-estimate-1} and \ref{c2-esti-20261},
together with the Evans-Krylov theorem \cite{Eva82, Kry83} and Schauder estimates, we obtain higher order estimates. Consequently, after passing to a subsequence if necessary, $h_{t_i}$ converges to a function $h$, where $h$ is a strictly
convex solution of Equation \eqref{32147} for $t=t_0$. This proves that $t_0\in S$, and hence $S$ is closed.

Therefore, $S=[0,1]$. In particular, equation \eqref{32147} with $t=1$, namely Equation \eqref{eqr-org-p},
admits a strictly convex solution. The uniqueness follows directly from Lemma \ref{32148}.
\end {proof}

%%%%%%%%%%%%%%%%%%%%%%%%%%%%%%%%%%%%%%%%%%%%%%%%%%%%%%%%%%%%%%%%%%%%%%%%%%%%%%%%%
%%%%%%%%%%%%%%%%%%%%%%%%%%%%%%%%%%%%%%%%%%%%%%%%%%%%%%%%%%%%%%%%%%%%%%%%%%%%%%%%%
\section{$L_p$ Minkowski problem of Fuchsian convex bodies: the homogeneous case $p=n+1$}
%%%%%%%%%%%%%%%%%%%%%%%%%%%%%%%%%%%%%%%%%%%%%%%%%%%%%%%%%%%%%%%%%%%%%%%%%%%%%%%%%
%%%%%%%%%%%%%%%%%%%%%%%%%%%%%%%%%%%%%%%%%%%%%%%%%%%%%%%%%%%%%%%%%%%%%%%%%%%%%%%%%

In this section, we consider Equation \eqref{eqr-org-p} in the homogeneous case $p=n+1$.
By suitably modifying the method in \cite{GL-99}, we are led to consider the following equation:
\begin{equation}\label{32142}
\begin{split}
\det(D^2 h-h I)=(-h)^{n-\varepsilon}f,
\end{split}
\end{equation}
for any small $\varepsilon>0$.

\subsection{The a Prior Estimates}

\begin{theorem}\label{c0-esti-20261-ho}
Let $f$ be a smooth positive function on $\mathbb{H}^n /G$.
Suppose that $h\in C^2(\mathbb{H}^n /G)$ is a strictly convex solution
 of Eq. \eqref{32142}. Then
$$\min_{ \mathbb{H}^n/G} f \leq (-h(x))^\varepsilon \leq \max_{ \mathbb{H}^n/G} f,
\quad \frac{|D h(x)|}{|h(x)|}\leq 1,
\qquad \forall x \in \mathbb{H}^n/ G.$$
\end{theorem}

\begin {proof}
The proof is similar to that of Theorem \ref{c0-esti-20261}.
\end {proof}

\begin{theorem}\label{32159}
Let $f$ be a smooth positive function on $\mathbb{H}^n /G$.
Suppose that $h\in C^2(\mathbb{H}^n /G)$ is a strictly convex solution of Eq.  \eqref{32142}. Define $$\widetilde{h}=\frac{h}{\min_{\mathbb{S}^{n}}(-h)}.$$ Then there exists a positive constant $C$, depending only on $n, G, \min_{\mathbb{H}^{n}/G} f$ and $\parallel f \parallel_{C^{2}(\mathbb{H}^{n}/G)}$ such that
\begin{equation*}
\begin{split}
\|\widetilde{h}(x)\|_{C^2}\leq C,\quad  \forall x\in \mathbb{H}^{n}/G.
\end{split}
\end{equation*}
\end {theorem}

\begin {proof}
We see that $\widetilde{h}$ satisfies
\begin{equation}\label{32144}
\begin{split}
\det(D^2\widetilde{h}-\widetilde{h}I)=
(-\widetilde{h})^{n-\varepsilon}[\min_{\mathbb{H}^{n}/G}(-h)]^{-\varepsilon}f.
\end{split}
\end{equation}
According to Theorem  \ref{c0-esti-20261-ho},   there exist positive constants $C$ depending on $n, G$ such that
\begin{equation}\label{32145}
\begin{split}
1\leq\widetilde{h}\leq\frac{\max_{\mathbb{H}^{n}/G}(-h)}{\min_{\mathbb{H}^{n}/G}(-h)}\leq C,
\end{split}
\end{equation}
and
\begin{equation}\label{32146}
\begin{split}
|D \widetilde{h}(x)|=\frac{-h(x)}{\min_{\mathbb{H}^{n}/G}(-h)}\frac{|D h(x)|}{|h(x)|}\leq \frac{\max_{\mathbb{H}^{n}/G}(-h)}{\min_{\mathbb{H}^{n}/G}(-h)}\frac{|D h(x)|}{|h(x)|}\leq C.
\end{split}
\end{equation}
Consider Equation \eqref{32144} together with \eqref{32145}-\eqref{32146},  Theorem \ref{c0-esti-20261-ho}, \ref{c2-esti-20261} yields
$$|D^{2}\widetilde{h}(z)|\leq C',$$
where $C'$ depends on $n, G$,  $\min_{\mathbb{H}^{n}/G} f$, and $\parallel f \parallel_{C^{2}(\mathbb{H}^{n}/G)}$, but independent of $\varepsilon$.
\end{proof}

\subsection{Existence and uniqueness of solutions}

\begin {lemma}\label{iejro-1}
Let $f$ be a smooth positive function. Suppose that $h_{l}$, $l=1,2$, are
two strictly convex solutions of
equation
\begin{equation*}
\begin{split}
\det(D^2h_l-h_l I) =(-h_{l})^{n}\gamma_{l}f,
\end{split}
\end{equation*}
where $\gamma_{l}$, $l=1, 2$, are constants. Then $\gamma_{1}=\gamma_{2}$.
\end {lemma}

\begin {proof}
Suppose that $G=\frac{h_{1}}{h_{2}}$ attains its maximum at $x_{0}$. Then at $x_{0}$
\begin{equation*}
\begin{split}
0=D \log G=\frac{D h_{1}}{h_{1}}-\frac{D h_{2}}{h_{2}}
\end{split}
\end{equation*}
and
\begin{equation*}
\begin{split}
0&\geq D^{2}\log G\\
&=\frac{D^{2} h_{1}}{h_{1}}-\frac{D h_{1}\otimes D h_{1}}{h_{1}^{2}}
-\frac{D^{2} h_{2}}{h_{2}}+\frac{D h_{2}\otimes D h_{2}}{h_{2}^{2}}\\
&=\frac{D^{2} h_{1}}{h_{1}}-\frac{D^{2} h_{2}}{h_{2}},
\end{split}
\end{equation*}
which implies  $h_{1}^{-1}(D^{2}h_1-h_1 I)\leq h_{2}^{-1}(D^{2}h_{2}-h_2 I)$.
Therefore,
\begin{equation*}
\begin{split}
\frac{\gamma_{1}}{\gamma_{2}}=\frac{(-h_{1})^{-n} \det(D^{2}h_1-h_1 I)}{(-h_{2})^{-n}\det(D^{2}h_1-h_1 I)}\geq 1.
\end{split}
\end{equation*}
 The treatment for $\frac{\gamma_{1}}{\gamma_{2}}\leq1$ is similar. Therefore $\gamma_{1}\equiv \gamma_{2}$.
\end {proof}

\begin {lemma}\label{iuerte}
Let $f$ be a smooth positive function. Suppose that $h$ and $\widehat{h}$ are two strictly convex solutions
of Equation  \eqref{eqr-org-p-1}.
Then, $h=\widehat{h}$.
\end {lemma}
\begin {proof}
Let
$$M(h)=\frac{\det(D^{2}h-hI)}{(-h)^{n}}.$$
Then,
$$M(h)-M(\widehat{h})=\gamma f-\gamma f=0.$$

Since $M$ is invariant under scaling, we may assume $h\geq\widehat{h}$ and $h(x_{0})=\widehat{h}(x_{0})$ for some point $x_{0}\in\mathbb{H}^{n}/ G$. Denote
\begin{equation*}
\begin{split}
h_{t}=th+(1-t)\widehat{h},\quad a_{ij}(t)=t(D^{2}h-hI)+(1-t)(D^{2} \widehat{h}-\widehat{h} I), \quad \forall\,0\leq t\leq1,
\end{split}
\end{equation*}
then
\begin{equation*}
\begin{split}
0=M(h)-M(\widetilde{h})=\int^{1}_{0}\frac{d}{dt}M(h_{t})dt=\sum_{i,j=1}^{n}b_{ij}(x)(h-\widehat{h})_{ij}+d(x)(h-\widehat{h}),
\end{split}
\end{equation*}
where
\begin{equation*}
\begin{split}
b_{ij}=\int^{1}_{0}(-h_{t})^{-n}\frac{\partial[\det(D^{2} h_t-h_t I)]}{\partial[a_{ij}(t)]}dt,
\end{split}
\end{equation*}
\begin{equation*}
\begin{split}
d=\int^{1}_{0}(-h_{t})^{-1-n} \left[\sum_{i=1}^{n}
\frac{\partial[\det(D^{2} h_t-h_t I)]}{\partial[a_{ii}(t)]}(-h_t) -n \det(D^{2} h_t-h_t I)] \right] dt.
\end{split}
\end{equation*}

It follows from the maximum principle that $h-\widehat{h}\equiv 0$ on $\mathbb{H}^{n}/ G$. Hence, the solution is unique.
\end {proof}

\begin {proof}[\textbf{{Proof of Theorem 1.2}}]
The uniqueness results can be easily obtained by Lemma \ref{iejro-1} and \ref{iuerte}. In the following, we prove the existence part by approximation.

For any small $\varepsilon$, Equation \eqref{32142} has a unique strictly convex solution $h_{\varepsilon}$. Denote $\widetilde{h}_{\varepsilon}=\frac{h_{\varepsilon}}{\min_{\mathbb{H}^{n}/G}(-h_{\varepsilon})}$.
Then $\widetilde{h}_{\varepsilon}$ satisfies
\begin{equation*}
\begin{split}
\det(D^{2}\widetilde{h}_{\varepsilon}-\widetilde{h}_{\varepsilon}I)
=(-\widetilde{h}_{\varepsilon})^{n-\varepsilon}[\min_{\mathbb{H}^{n}/G}(-\widetilde{h}_{\varepsilon})]^{-\varepsilon}f.
\end{split}
\end{equation*}
Letting $\varepsilon \rightarrow 0^{+}$, we have $|D (\widetilde{h}_{\varepsilon})^{\varepsilon}|=\varepsilon(-\widetilde{h}_{\varepsilon})^{\varepsilon-1}|D (\widetilde{h}_{\varepsilon})|\rightarrow 0$ by \eqref{32145}-\eqref{32146}. Then $[\min_{\mathbb{H}^{n}/G}(-\widetilde{h}_{\varepsilon})]^{\varepsilon}$ converges to a positive constant $\gamma$. Thus $\widetilde{h}_{\varepsilon}$ converges to a strictly convex solution $h$ of Equation \eqref{eqr-org-p-1}.
\end {proof}

\section{$L_p$ Minkowski problem of Fuchsian convex bodies for $p>n+1$}

In this section, we consider Equation \eqref{eqr-org-p} in the supcritical range $p>n+1$. 

Fix $p>n+1$, and put
$$\alpha:=p-n-1>0,\qquad  p_t:=n+1+t\alpha,\quad 0\leq t\leq1.$$
Instead of solving \eqref{eqr-org-p}  directly,  we seek a pair $(h,\gamma)$, with $h<0$ and $\gamma>0$, satisfying
\begin{equation}\label{eq:normalized-family}
\left\{
\begin{aligned}
    \det\bigl(D^2h-hI\bigr)
        &=\gamma f\,(-h)^{p_t-1},\\
    \int_{\mathbb{H}^n /G}\log (-h)\,d\sigma&=0.
\end{aligned}
\right.
\end{equation}
At $t=0$, the system reduces to a critical eigenvalue problem. As established in Theorem \ref{theorem-1-1-2}, equation \eqref{eq:normalized-family} admits a unique solution at this parameter value.

%%%%%%%%%%%%%%%%%%%%%%%%%%%%%%%%%%%%%%%%%%%%%%%%%%%%%%%%%%%%%%%%%%%%%%%%%%%%%%%%%
\subsection{\textbf{The a Prior Estimates}}
%%%%%%%%%%%%%%%%%%%%%%%%%%%%%%%%%%%%%%%%%%%%%%%%%%%%%%%%%%%%%%%%%%%%%%%%%%%%%%%%%

We will first establish $C^0$ and $C^1$ estimates.

\begin{theorem}\label{c1-esti-202612}
Let $p>n+1$, $f$ be a smooth positive function on $\mathbb{H}^n /G$.
Suppose that $(h, \gamma)$ is a strictly convex solution of Eq. \eqref{eq:normalized-family} for some $t\in [0, t]$. Then
\begin{equation}\label{eq:c0-log}
-e^{D}\leq h\leq -e^{-D}, \qquad   |\nabla\log h|<1
\end{equation}
and
\begin{equation}\label{eq:gamma-bounds}
    \frac{e^{-\alpha D}}{\max_{\mathbb{H}^n /G} f}
    \leq\gamma\leq
    \frac{e^{\alpha D}}{\min_{\mathbb{H}^n /G} f},
\end{equation}
where $D:=\operatorname{diam}(\mathbb{H}^n /G)$
\end{theorem}

\begin{proof}
By the inequality \eqref{GE}, we have
$$|\nabla\log (-h)|<1.$$
It follows that
$$\operatorname{osc}_{\mathbb{H}^n /G}\log (-h)\leq \operatorname{diam}({\mathbb{H}^n /G})=D.$$
The normalization in \eqref{eq:normalized-family} gives
$ \int_{\mathbb{H}^n /G}\log (-h)\,d\sigma=0.$ Thus
$$    -D\leq\log (-h)\leq D.$$
This proves \eqref{eq:c0-log}.

Assume that $h$ achieves its minimum at some point $x_0\in \mathbb{H}^n /G$.
At $x_0$, $D^2 h\geq0$,
and hence $D ^2h-h I\geq (-h)I$. Using \eqref{eq:normalized-family}, we obtain at $x_0$
$$\gamma f(-h)^{p_t-1}=\det\bigl(D^2h-hI\bigr)\geq (-h)^n.$$
Since $p_t-1=n+t\alpha$, this yields at $x_0$
$$\gamma  \geq\frac{(-h)^{-t\alpha}}{f}
\geq\frac{e^{-\alpha D}}{\max_{\mathbb{H}^n /G} f}.$$
Similarly, at a maximum point $x_1$ of $h$, we can obtain at $x_1$
$$\gamma\leq\frac{(-h)^{-t\alpha}}{f}\leq\frac{e^{\alpha D}}{\min_{\mathbb{H}^n /G} f}.$$
This proves \eqref{eq:gamma-bounds}.
\end{proof}

Combining with Theorem \ref{c2-esti-20261} and Theorem \ref{c1-esti-202612}  we obtain the following conclusion.

\begin{theorem}\label{lem:c2-ellipticity}
Let $p>n+1$ and $f$ be a smooth positive function on $\mathbb{H}^n /G$. There exists a constant $C$, independent of $t\in[0,1]$, such that every strictly convex solution of
\eqref{eq:normalized-family} satisfies
$$\|h\|_{C^2(\mathbb{H}^n /G)}\leq C.$$
Furthermore, there are constants $0<\lambda\leq\Lambda$, independent of $t$, such that
\begin{equation}\label{eq:uniform-ellipticity-u}
\lambda I
\leq D^2h-hI
\leq\Lambda I.
\end{equation}
\end{theorem}

\begin{proof}
By Theorem \ref{c1-esti-202612}, $h$ and $\gamma$ have uniform
upper and lower bounds. In particular,
$$\widetilde f:=\gamma f$$
has a uniform positive lower bound and a uniform $C^2$ upper bound.
The $C^2$ estimate established in Thorem  \ref{c2-esti-20261}, gives
$$
\|h\|_{C^2(\mathbb{H}^n /G)}\leq C.
$$
This proves the first assertion. The upper bound in \eqref{eq:uniform-ellipticity-u} follows immediately.
For the lower bound, Theorem \ref{c1-esti-202612} gives
$$
\det(D^2h-hI)
=\gamma f (-h)^{p_t-1}\geq c_0>0,
$$
where $c_0$ is independent of $t$. Since all eigenvalues of
$D^2h-hI$ have a uniform upper bound, their product being
bounded below by $c_0$ implies that each eigenvalue has a uniform
positive lower bound. This proves
\eqref{eq:uniform-ellipticity-u}.
\end{proof}

We now introduce logarithmic variables
$$
w:=\log (-h),\qquad c:=\log\gamma,
$$
and set $B[w]:=I-\nabla^2w-dw\otimes dw$.
Since
$$
D^2h
=-e^w\bigl(\nabla^2w+dw\otimes dw\bigr),
$$
we have
$$
D^2h-hI=e^wB[w].
$$
Thus \eqref{eq:normalized-family} is equivalent to
\begin{equation}\label{eq:w-family}
\left\{
\begin{aligned}
    \log\det B[w]-t\alpha w-c-\log f&=0,\\
    \int_{\mathbb{H}^n /G} w\,d\sigma&=0.
\end{aligned}
\right.
\end{equation}
where $B[w]>0$. By Theorem \ref{c1-esti-202612} and \ref{lem:c2-ellipticity}, there are uniform constants $0<\lambda_0\leq\Lambda_0$ such that
\begin{equation}\label{eq:B-ellipticity}
    \lambda_0 I\leq B[w]\leq\Lambda_0 I
\end{equation}
for every solution of \eqref{eq:w-family}. Indeed,
$$
B[w]=-h^{-1}(D^2h-hI),
$$
and $h$ is uniformly bounded above and below.

Since Equation \eqref{eq:normalized-family} is concave  and uniformly
elliptic by \eqref{eq:B-ellipticity}, Evans--Krylov theorem,
followed by Schauder estimates, gives a H\"{o}lder exponent
$\beta_0\in(0,1)$ and a constant $C$, both independent of $t$,
such that
\begin{equation}\label{eq:high-order-estimate}
    \|w\|_{C^{4,\beta_0}(\mathbb{H}^n /G)}+|c|\leq C.
\end{equation}
Here we use that $f$ is smooth and that $t\alpha$ remains in a
bounded interval. In what follows, fix once and for all $0<\beta<\beta_0$.

%%%%%%%%%%%%%%%%%%%%%%%%%%%%%%%%%%%%%%%%%%%%%%%%%%%%%%%%%%%%%%%%%%%%%%%%%%%%%%%%%
\subsection{The Fredholm formulation}
%%%%%%%%%%%%%%%%%%%%%%%%%%%%%%%%%%%%%%%%%%%%%%%%%%%%%%%%%%%%%%%%%%%%%%%%%%%%%%%%%

Define the Banach spaces
$$
    X_0:=
    \left\{
        w\in C^{4,\beta}(\mathbb{H}^n /G):
        \int_{\mathbb{H}^n /G}w\,d\sigma=0
    \right\},
    \qquad
    Y:=C^{2,\beta}(\mathbb{H}^n /G).
$$
Let
$$
    \mathcal A:=
    \left\{
       (w,c)\in X_0\times\mathbb R:
       B[w]>0
    \right\}.
$$
This is an open subset of $X_0\times\mathbb R$. For
$t\in[0,1]$, define
\begin{equation}\label{eq:Ft}
    \mathcal F_t:\mathcal A\longrightarrow Y
\end{equation}
by
\begin{equation}\label{eq:Ft-definition}
    \mathcal F_t(w,c)
    :=
    \log\det B[w]-t\alpha w-c-\log f.
\end{equation}
The map $(t,w,c)\mapsto\mathcal F_t(w,c)$ is $C^2$ on $[0,1]\times\mathcal A$.

\begin{lemma}
\label{lem:fredholm}
For every $t\in[0,1]$ and every $(w,c)\in\mathcal A$, the
linearization
$$
    D\mathcal F_t(w,c):
    X_0\times\mathbb R\longrightarrow Y
$$
is Fredholm of index zero. Moreover, the family of these Fredholm
operators is orientable.
\end{lemma}

\begin{proof}
For $(\phi,\eta)\in X_0\times\mathbb R$, a direct differentiation
gives
\begin{equation}\label{eq:general-linearization}
\begin{aligned}
    D\mathcal F_t(w,c)(\phi,\eta)
    =    -B^{ij}\nabla_{ij}\phi
    -2B^{ij}w_i\nabla_j\phi-t\alpha\phi-\eta,
\end{aligned}
\end{equation}
where $B^{ij}$ denotes the inverse matrix of $B[w]$.

To see that this operator is Fredholm of index zero, consider the
continuous family
\begin{equation}\label{eq:fredholm-homotopy}
\begin{aligned}
    \mathcal L_s(\phi,\eta):={}&
    -\bigl((1-s)B^{ij}+s g^{ij}\bigr)\nabla_{ij}\phi\\
    &-2(1-s)B^{ij}w_i\nabla_j\phi
    -(1-s)t\alpha\phi-\eta,
    \qquad 0\leq s\leq1.
\end{aligned}
\end{equation}
For every $s\in[0,1]$, the principal coefficient matrix
$$
    (1-s)B^{ij}+s g^{ij}
$$
is positive definite. Let $P_s:C^{4,\beta}(\mathbb{H}^n /G)\to C^{2,\beta}(\mathbb{H}^n /G)$
denote the differential part of $\mathcal L_s$, without the
constant parameter $\eta$. Since $P_s$ is a uniformly elliptic
second-order operator on the closed manifold $\mathbb{H}^n /G$, it is Fredholm
of index zero. Restricting its domain to the codimension-one
subspace $X_0$ decreases the index by one, while adjoining the
one-dimensional variable $\eta$ increases the index by one.
Therefore $\mathcal L_s:X_0\times\mathbb R\to Y$ is Fredholm
of index zero. Its index is constant along the homotopy.

At $s=1$, the operator is
$$
    \mathcal L_*(\phi,\eta)=-\Delta\phi-\eta.
$$
We claim that
$$
    \mathcal L_*:X_0\times\mathbb R\longrightarrow Y
$$
is an isomorphism. Indeed, given $u\in Y$, set
$$
    \eta=-\frac{1}{\operatorname{Vol}(\mathbb{H}^n /G)}
                  \int_{\mathbb{H}^n /G}u\,d\mu_g.
$$
Then $u+\eta$ has zero integral, and the equation
$$
    -\Delta\phi=u+\eta,\qquad \int_{\mathbb{H}^n /G}\phi\,d\sigma=0
$$
has a unique solution $\phi\in C^{4,\beta}(\mathbb{H}^n /G)$. Thus
$\mathcal L_*$ is an isomorphism, so its Fredholm index is zero.
It follows that every operator in \eqref{eq:fredholm-homotopy},
including $D\mathcal F_t(w,c)$, has Fredholm index zero.

Finally, \eqref{eq:fredholm-homotopy} gives a continuous homotopy
from the family $D\mathcal F_t(w,c)$ to the fixed isomorphism
$\mathcal L_*$. Consequently, the family of derivatives is
orientable.
\end{proof}

\begin{lemma}
\label{lem:proper}
There exist $R>0$ and $\delta>0$ such that the open set
$$
    \mathcal O:=
    \left\{
       (w,c)\in X_0\times\mathbb R:
       \|w\|_{C^{4,\beta}}+|c|<R,\quad
       B[w]>\delta I
    \right\}
$$
has the following properties:
\begin{enumerate}
\item[(\romannumeral1)] $0\notin\mathcal F_t(\partial\mathcal O)$ for every $t\in[0,1]$;

\item[(\romannumeral2)] the homotopy
$$
    \mathcal F:[0,1]\times\overline{\mathcal O}\longrightarrow Y,
    \qquad
    \mathcal F(t,w,c)=\mathcal F_t(w,c),
$$
is proper.
\end{enumerate}
\end{lemma}

\begin{proof}
The uniform estimate \eqref{eq:high-order-estimate} and the
ellipticity estimate \eqref{eq:B-ellipticity} show that there are
constants $R_0>0$ and $\delta_0>0$, independent of $t$, such
that every zero of $\mathcal F_t$ satisfies
$$
    \|w\|_{C^{4,\beta}}+|c|\leq R_0,
    \qquad B[w]\geq\delta_0 I.
$$
Choose $R>R_0$ and $0<\delta<\delta_0$. Then (i) follow.

We prove (ii). Let $K\subset Y$ be compact, and suppose that
$$
    (t_j,w_j,c_j)\in[0,1]\times\overline{\mathcal O},
    \qquad
    \mathcal F_{t_j}(w_j,c_j)=h_j\in K.
$$
After passing to a subsequence, we may assume
$t_j\to t$, $c_j\to c$, $h_j\to h$ in $[0,1]$, $\ \mathbb R$ and  $Y$respectively. Since $\{w_j\}$ is bounded in $C^{4,\beta}(\mathbb{H}^n /G)$, after taking a further subsequence,
$$
    w_j\to w\quad\text{in }C^{4,\beta'}(\mathbb{H}^n /G).
$$
for any $\beta' \in (0, \beta)$. In particular, $B[w_j]\to B[w]$ uniformly, and
$$
    B[w]\geq\delta I.
$$
The lower semicontinuity of the $C^{4,\beta}$ norm under this
convergence also gives
$$
    \|w\|_{C^{4,\beta}}+|c|\leq R,
$$
so $(w,c)\in\overline{\mathcal O}$. Passing to the limit in the
equation gives
$$
    \mathcal F_t(w,c)=h.
$$

It remains to strengthen the convergence to $C^{4,\beta}$.
Put $v_j=w_j-w$. Since $w_j\to w$ in $C^2$ and
$B[w]\geq\delta I$, for all sufficiently large $j$ the
interpolating functions
$$
    w_{j,s}:=w+s(w_j-w),\qquad 0\leq s\leq1,
$$
satisfy
$$
    B[w_{j,s}]\geq\frac{\delta}{2}I.
$$
The fundamental theorem of calculus applied to
$\mathcal F_{t_j}$ in the $w$-variable yields
$$
    \overline{\mathcal L}_j v_j
    =
    h_j-h+(t_j-t)\alpha w+(c_j-c),
$$
where
$$
\begin{aligned}
    \overline{\mathcal L}_j v
    :=\int_0^1\bigl[
       -B[w_{j,s}]^{ik}\nabla_{ik}v
       -2B[w_{j,s}]^{ik}(w_{j,s})_i\nabla_kv
       -t_j\alpha v
    \bigr]\,ds.
\end{aligned}
$$
The operators $\overline{\mathcal L}_j$ are uniformly elliptic.
Moreover, their coefficients are uniformly bounded in
$C^{2,\beta}$, because $w_j$ and $w$ are bounded in
$C^{4,\beta}$. The higher-order Schauder estimate therefore gives
$$
    \|v_j\|_{C^{4,\beta}}
    \leq C\left(
       \|\overline{\mathcal L}_jv_j\|_{C^{2,\beta}}
       +\|v_j\|_{C^0}
    \right).
$$
The right-hand side tends to zero. Hence
$$
    w_j\to w\quad\text{in }C^{4,\beta}(\mathbb{H}^n /G).
$$
Together with $c_j\to c$ and $t_j\to t$, this proves that
$\mathcal F^{-1}(K)\cap([0,1]\times\overline{\mathcal O})$
is compact. Thus the homotopy is proper.
\end{proof}

%%%%%%%%%%%%%%%%%%%%%%%%%%%%%%%%%%%%%%%%%%%%%%%%%%%%%%%%%%%%%%%%%%%%%%%%%%%%%%%%%
\subsection{Proof of Theorem \ref{theorem-1-1-3}}
%%%%%%%%%%%%%%%%%%%%%%%%%%%%%%%%%%%%%%%%%%%%%%%%%%%%%%%%%%%%%%%%%%%%%%%%%%%%%%%%%

We will prove Theorem \ref{theorem-1-1-3} by the degree theory for proper oriented $C^2$ Fredholm maps of index zero
(see \cite{FPR92,FPR94}).

By Lemmas \ref{lem:fredholm} and
\ref{lem:proper}, the homotopy $\mathcal F_t$ is an admissible
Fredholm homotopy on $\mathcal O$. Consequently, its degree is
well defined and invariant under $t$. At $t=0$, the equation $\mathcal F_0(w,c)=0$ is equivalent to
$$
    \det\bigl(D^2h-hI\bigr)=\gamma f (-h)^n,
    \qquad
    \int_{\mathbb{H}^n /G}\log (-h)\,d\sigma=0.
$$
By Theorem \ref{theorem-1-1-2}, it has a unique solution, which we denote by $(w_0,c_0)$.

We next show that this zero is nondegenerate. Let $B_0:=B[w_0]$, the linearization at $(w_0,c_0)$ is
\begin{equation}\label{eq:linearization-critical}
    D\mathcal F_0(w_0,c_0)(\phi,\eta)
    =
    -B_0^{ij}\nabla_{ij}\phi
    -2B_0^{ij}(w_0)_i\nabla_j\phi-\eta.
\end{equation}
Suppose that
$$
    D\mathcal F_0(w_0,c_0)(\phi,\eta)=0.
$$
Then
\begin{equation}\label{eq:kernel-equation}
    B_0^{ij}\nabla_{ij}\phi
    +2B_0^{ij}(w_0)_i\nabla_j\phi
    =-\eta,
    \qquad
    \int_{\mathbb{H}^n /G}\phi\,d\mu_g=0.
\end{equation}
Let $x_+$ and $x_-$ be maximum and minimum points of $\phi$,
respectively. At $x_+$,
$$
    \nabla\phi=0,\qquad \nabla^2\phi\leq0.
$$
Since $B_0$ is positive definite, \eqref{eq:kernel-equation}
implies  $\eta\geq0$. At $x_-$,
$$
    \nabla\phi=0,\qquad \nabla^2\phi\geq0,
$$
so  $\eta\leq0$. Therefore $\eta=0$ and the Equation \eqref{eq:kernel-equation} becomes a homogeneous uniformly
elliptic equation with no zero-order term. The strong maximum
principle implies that $\phi$ is constant. The zero-mean
normalization then gives $\phi\equiv0$. Thus
$$
    \ker D\mathcal F_0(w_0,c_0)=\{0\}.
$$
By Lemma \ref{lem:fredholm}, this linearization has Fredholm index
zero. It is therefore an isomorphism. Since $(w_0,c_0)$ is the unique zero of $\mathcal F_0$ in $\mathcal O$, we obtain
$$
    \deg(\mathcal F_0,\mathcal O,0)=\pm1\neq0.
$$
Homotopy invariance yields
$$
    \deg(\mathcal F_1,\mathcal O,0)
    =
    \deg(\mathcal F_0,\mathcal O,0)
    \neq0.
$$
In particular, there exists $(w_1,c_1)\in\mathcal O$ such that
$$
    \mathcal F_1(w_1,c_1)=0.
$$
Recall that $\alpha=p-n-1>0$. Set
$$ \gamma:=e^{c_1},  \qquad u:=\gamma^{1/\alpha} e^{w_1}.
$$
Since $p_1=p$, it can be easily calculated that the equation $\mathcal F_1(w_1,c_1)=0$ is equivalent to
\begin{equation*}
    \det\bigl(D^2h-hI\bigr)= f\,(-h)^{p-1}.
\end{equation*}
Since $f$ is smooth and the equation is uniformly elliptic,
standard Schauder theory gives $h\in C^\infty(\mathbb{H}^n /G)$.
This proves Theorem \ref{theorem-1-1-3}.

\bigskip
\textbf{Conflict of interest statement:}
On behalf of all authors, the corresponding author states that there is no conflict of interest.

\textbf{Data availability statement:}
No datasets were generated or analysed during the current study.


\bigskip

\bigskip

\begin{thebibliography}{50}
\setlength{\itemsep}{-0pt} \small

\bibitem{Al1} A. D. Aleksandrov, On the theory of mixed volumes. III. Extensions of two theorems of Minkowski
on convex polyhedra to arbitrary convex bodies, Mat. Sb., 3 (1938) 27-46.

\bibitem{Al2} A. D. Aleksandrov, On the surface area measure of convex bodies, Mat. Sb., 6 (1939) 167-174.

\bibitem{Al3} A. D. Aleksandrov, Uniqueness theorems for surfaces in the large. I, Vestnik Leningrad. Univ., 11.19
(1956) 5-17.

\bibitem{And94} B. Andrews, Contraction of convex hypersurfaces in Euclidean space,
Calc. Var. Partial Differential Equations, 2 (1994), 151-171.

\bibitem{BLYZ13} K. J. B\"or\"oczky, E. Lutwak, D. Yang and G. Zhang, The logarithmic Minkowski problem, J. Amer.
Math. Soc., 26 (2013) 831-852.

\bibitem{BCD-17}
S. Brendle, K. Choi and P. Daskalopoulos,
Asymptotic behavior of flows by powers of the Gaussian curvature, Acta Math. 219 (2017),  1-16.

\bibitem{CLZ19} S. Chen, Q. R. Li and G. Zhu, The logarithmic Minkowski problem for non-symmetric measures,
Trans. Amer. Math. Soc., 371 (2019) 2623-2641.

\bibitem{CY76} S. Y. Cheng and S. T. Yau, On the regularity of the solution of the $n$-dimensional Minkowski problem,
Comm. Pure Appl. Math., 29 (1976) 495-516.

\bibitem{CW06} K. S. Chou and X. J. Wang, The $L_p$-Minkowski problem and the Minkowski problem in centroaffine
geometry, Adv. Math., 205 (2006) 33-83.

\bibitem{Eva82}
L.  Evans, Classical solutions of fully nonlinear, convex, second-order elliptic equations,
Comm. Pure Appl. Math., 35 (1982), 333-363.

\bibitem{FF13}
F. Fillastre, Fuchsian convex bodies: basics of Brunn--Minkowski theory,
Geom. Funct. Anal., 23 (2013), 121-167.

\bibitem{FPR92}
P. M. Fitzpatrick, J. Pejsachowicz and P. J. Rabier,
The degree of proper $C^2$ Fredholm mappings. I, J. Reine Angew. Math., 427 (1992), 1-34.

\bibitem{FPR94}
P. M. Fitzpatrick, J. Pejsachowicz and P. J. Rabier,
Orientability of Fredholm families and topological degree for orientable nonlinear Fredholm mappings, J. Funct. Anal., 124 (1994), 1-39.

\bibitem{Fir62} W. J. Firey, p-means of convex bodies, Math. Scand. 10 (1962) 17-24 .

\bibitem{Gu02} P.F. Guan,  Topics in geometric fully nonlinear equations, (2002),  Lecture Notes.

\bibitem{GL-99} P.F. Guan, C. Lin, On equation $\det(u_{ij}+\delta_{ij}u)=u^p f$ on $S^n$,
manuscript, (1999).

\bibitem{HLYZ05} D. Hug, E. Lutwak, D. Yang and G. Zhang, On the $L_p$ Minkowski problem for polytopes, Discrete
Comput. Geom., 33 (2005) 699-715.

\bibitem{JLW18} H. Jian, J. Lu and X. J. Wang, A priori estimates and existence
of solutions to the prescribed centroaffine curvature problem, J. Funct. Anal., 274 (2018) 826-862.

\bibitem{JLZ16} H. Jian, J. Lu and G. Zhu, Mirror symmetric solutions to the centro-affine Minkowski problem, Calc.
Var. Partial Differential Equations, 55 (2016) Art. 41, 22 pp.

\bibitem{Kry83} N.  Krylov, Boundedly inhomogeneous elliptic and parabolic equations in a domain,
Izv. Akad. Nauk SSSR Ser. Mat.,
47 (1983), 75-108.

\bibitem{Le38} H. Lewy, On differential geometry in the large. I. Minkowski's problem, Trans. Amer. Math. Soc.,
43 (1938) 258-270.

\bibitem{Lu-1} J. Lu, Nonexistence of maximizers for the functional of the centroaffine Minkowski problem, Sci.
China Math., 61 (2018) 511-516.

\bibitem{Lu-2} J. Lu, A remark on rotationally symmetric solutions to the centroaffine Minkowski problem, J. Differential
Equations, 266 (2019) 4394-4431.

\bibitem{Lu-3} J. Lu and X. J. Wang, Rotationally symmetric solutions to the Lp-Minkowski problem, J. Differential
Equations, 254 (2013) 983-1005.

\bibitem{Lu1} E. Lutwak, The Brunn-Minkowski-Firey theory. I. Mixed volumes and the Minkowski problem, J.
Differential Geom., 38 (1993) 131-150.

\bibitem{Lu2} E. Lutwak, The Brunn-Minkowski-Firey theory. II. Affine and geominimal surface areas, Adv. Math.,
118 (1996) 244-294.

\bibitem{Mit}
D. Mitrinovi\'c, Analytic Inequalities, Springer-Verlag, 1970, Grundlehren der mathematischen Wissenschaften.

\bibitem{Min1} H. Minkowski, Allgemeine Lehrs\"atze \"uber die konvexen Polyeder, Nachr. Ges. Wiss. Gottingen,
(1897) 198-219.

\bibitem{Min2} H. Minkowski, Volumen und Oberfl\"ache, Math. Ann., 57 (1903) 447-495.

\bibitem{Ni53} L. Nirenberg, The Weyl and Minkowski problems in differential geometry in the large, Comm. Pure
Appl. Math., 6 (1953) 337-394.

\bibitem{OS83}
O. Oliker and A. Simon, Complete spacelike hypersurfaces with prescribed
Gauss curvature in Lorentz space, J. Differential Geometry,
21 (1985), 289-328.

\bibitem{Po52} A. V. Pogorelov, Regularity of a convex surface with given Gaussian curvature, Mat. Sbornik N.S.,
(1952) 88-103.

\bibitem{Sch14} Schneider, Convex Bodies: The Brunn-Minkowski Theory. (2014)

\bibitem{Zh14} G. Zhu, The logarithmic Minkowski problem for polytopes, Adv. Math., 262 (2014) 909-931.

\bibitem{Zh15} G. Zhu, The centro-affine Minkowski problem for polytopes, J. Differential Geom., 101 (2015) 159-174.
\end{thebibliography}
\end{document}